\documentclass[reqno]{amsart}
\usepackage{amssymb}
\usepackage{graphicx}

\usepackage[usenames, dvipsnames]{color}
\usepackage{verbatim}
\usepackage{mathrsfs}

\numberwithin{equation}{section}

\newtheorem{theorem}{Theorem}[section]

\newtheorem{lemma}[theorem]{Lemma}
\newtheorem{prop}[theorem]{Proposition}

\theoremstyle{definition}
\newtheorem{remark}[theorem]{Remark}

\theoremstyle{definition}
\newtheorem{definition}[theorem]{Definition}

\theoremstyle{definition}

\makeatletter
\def\dashint{\operatorname%
{\,\,\text{\bf-}\kern-.98em\DOTSI\intop\ilimits@\!\!}}
\makeatother

\def\\det{\text{det}}

\def\.5{\frac{1}{2}}

\newcommand{\RN}[1]{%
  \textup{\uppercase\expandafter{\romannumeral#1}}%
}

\renewcommand{\epsilon}{\varepsilon}

\newcounter{marnote}

\begin{document}
\title[Exponential Convergence behaviors]{Exponential Convergence at Infinity of Ancient Solutions to the Parabolic Monge--Amp\`ere Equation}

\author[J. Bao]{Jiguang Bao}
\address[J. Bao]{School of Mathematical Sciences, Beijing Normal University, Laboratory of Mathematics and Complex Systems, Ministry of Education, Beijing 100875, China.}
\email{jgbao@bnu.edu.cn}

\author[Z. Liu]{Zixiao Liu}
\address[Z. Liu]{School of Mathematics, Statistics and Mechanics, Beijing University of Technology, Beijing 100124, China}
\email{liuzixiao@bjut.edu.cn}

\author[K. Yan]{Kui Yan\textsuperscript{*}}
\address[K. Yan]{School of Mathematics and Statistics, Jiangxi Normal University, Nanchang 330022, China.}
\email{202231130028@mail.bnu.edu.cn}

\footnotetext[1]{corresponding author}

\date{\today} 

\begin{abstract}
In this paper, we obtain exponential convergence behavior at infinity of p-convex viscosity ancient solutions to the parabolic Monge--Amp\`ere equation $-u_t\det D_x^2u=1$ outside a bounded set. This result refines the power-law decay behavior, relaxes the regularity assumption on the solution in prior work, and is fundamentally different from the elliptic case.

\end{abstract}

\maketitle

\section{Introduction and Main Results} \label{introduction and main results}

The Monge--Amp\`ere equation plays a fundamental role in diverse areas of mathematics, including geometry and applied analysis. The classical Jörgens--Calabi--Pogorelov \cite{j54,c58,p72} theorem states that every entire convex $C^2$ solution of $\det D_x^2u=1$ in $\mathbb{R}^n$ must be a quadratic polynomial. Cheng--Yau \cite{cy86} provided a simpler and more analytical proof. Caffarelli \cite{c95} extended the classical Jörgens--Calabi--Pogorelov theorem to the framework of viscosity solutions. Jost--Xin \cite{jx01} developed an alternative proof.

Caffarelli--Li \cite{cl03} obtained asymptotic behaviors of solutions to  $\det D_x^2u=f$ in $\mathbb{R}^n$, when $\text{supp}(f-1)$ is bounded in $\mathbb{R}^n$. To be concrete, there exist a positive-definite symmetric \(n\times n\) matrix $A$ with $\det A=1$, $b\in\mathbb{R}^n$ and $c\in\mathbb{R}^1$, such that
\[
\limsup_{|x|\rightarrow\infty}|x|^{n-2+i}\left|D_x^i\left( u-p\right)(x)\right| <\infty,\quad n\ge3,
\]
\[
\limsup_{|x|\rightarrow\infty}|x|^{1+i}\left|D_x^i\left( u(x)-p(x)-d\ln\sqrt{x^TAx}\right)\right| <\infty,\quad n=2,
\]
where $i\in\mathbb{N}$ and
\[
p(x):=\frac{1}{2}x'Ax+b\cdot x+c,\quad d:=\frac{1}{2\pi}\int_{\mathbb{R}^2}\left(f-1\right)dx.
\]
There are also many extensive studies on the asymptotic behaviors of solutions, see \cite{blz15,fmm99,h20,lb1,lb2,lb3,lb4,lb5}.

Krylov \cite{k76} first introduced the parabolic Monge--Amp\`ere equations
\begin{equation}\label{pma1}
-u_t\det D_x^2u=f,
\end{equation}
which are closely relevant to the Aleksandrov--Bakelman--Pucci type maximal principle for parabolic equations \cite{k76,t85ab}, controlled diffusion process \cite{k81a,k81b}, wearing of stones \cite{f74}, and deformation of surface related to Gauss--Kronecker curvature \cite{t85}. 

For the reader's convenience, we introduce some notations here. Let $\mathbb{R}^{n+1}_-:=\mathbb{R}^n\times(-\infty,0]$. A function $u(x,t)$ defined in $\mathbb{R}^{n+1}_-$ is called p-convex if it is convex in $x$ and nonincreasing in $t$. We use $u_t$ or $D_tu$ to denote $u$'s derivative with respect to $t$ variable. We denote $D_x^i D_t^j u$ as $u$'s mixed derivative, which is $i\text{-th}$ order with respect to $x$ variable and $j\text{-th}$ order with respect to $t$ variable. We say that $u$ is $\tilde{C}^k(k\in\mathbb{N}^+)$ if $D_x^i D_t^j u$ is continuous for $i,j\in\mathbb{N}$ and $i+2 j \leq k$. Take the notation $|(x,t)|_p:=\left(|x|^2+|t|\right)^{\frac{1}{2}}$ for $(x,t)\in \mathbb{R}^{n+1}_-$, which will be frequently used. 

Guti\'errez--Huang \cite{gh98} proved that, when there exist $m_{1},m_{2}>0$ such that
\begin{equation}\label{ut}
m_{1}\le -u_t\le m_{2}\quad \text{in} \quad \mathbb{R}^{n+1}_-
\end{equation}
and $f\equiv1$, the ancient p-convex $\tilde{C}^4$ solution to \eqref{pma1} must be of the form $-\tau t+p(x)$, where $\tau>0$ and $p(x)$ is a convex quadratic polynomial. Zhang--Bao--Wang \cite{zbw18} obtained asymptotic behaviors of $\tilde{C}^2$ ancient solutions when the support of $f-1$ is bounded and $n\ge3$. To be concrete, denote
\[
t_*:=\inf\{t\le0:(x,t)\in\text{supp}\left(f-1\right)\},
\]
then $u\equiv -\tau t+p(x)$ in $\mathbb{R}^n\times\left(-\infty,t_*\right]$ and for a positive constant $C$
\[
|x|^{n-2+i+2j}\left|D_x^iD_t^j\left( u(x,t)-p(x)+\tau t\right)\right| \le C,\quad |x|\ge C,
\]
where $t\in\left(t_*,0\right]$. For $n\ge1$, Yan--Bao \cite{yb25} derived that, for every $\gamma>0$
\[
|x|^{\gamma-2+i+2j}\left|D_x^iD_t^j\left( u(x,t)-p(x)+\tau t\right)\right| \le C,\quad |x|\ge C.
\]

Bao--Liu \cite{bl25} considered the $\tilde{C}^2$ solution to the Lagrangian mean curvature flow
\[
u_t=\sum_{i=1}^n\text{arctan}\lambda_i\left(D_x^2u\right)+g\quad \text{in} \quad \mathbb{R}^{n+1}_-,
\]
where $\lambda_1\left(A\right),\cdots,\lambda_n\left(A\right)$ denote the eigenvalues of $A$ and $\text{supp}(g)$ is bounded. Combined with another condition on $u$ there, they obtained that there exist an $n\times n$ symmetric matrix $A$, $b\in\mathbb{R}^n$, $c\in\mathbb{R}^1$ and $\tau:=\sum_{i=1}^n\text{arctan}\lambda_i\left(A\right)$ such that
\[
u\equiv \tau t+\frac12x^TAx+b\cdot x+c\quad\text{in}\quad\mathbb{R}^n\times(-\infty,t^*].
\]
For $t\in(t^*,0]$ and $\bar{A}:=I+A^2$, there exists a positive constant $C$ such that
\[
\left(t-t^*\right)^{\frac{n}{2}-2}\left(x^T\bar{A}x\right)e^{\frac{x^T\bar{A}x-C\left|\bar{A}x\right|}{4\left(t-t^*\right)}}\left|u-\left(\tau t+\frac12x^TAx+b\cdot x+c\right)\right|\le C,\quad |x|\ge C,
\]
where
\[
t^*:=\inf\{t\le0:(x,t)\in\text{supp}\left(g\right)\},
\]
and $C$ is a positive constant. Before this result some important results on Liouville-type rigidity of the Lagrangian mean curvature flow have been achieved, see \cite{ny11,bww25}.

In this paper, we establish an exponential decay estimate for the solution of \eqref{pma1}. If \(f\equiv1\), the conclusion follows directly from the Liouville theorem for ancient solutions. Hence, throughout this paper, we assume that \(\operatorname{supp}(f-1)\neq\varnothing\).

\begin{theorem}\label{exponentialpma1}
For $n\ge1$, let $f\in \tilde{C}^0(\mathbb{R}^{n+1}_{-})$ be a positive function with $\text{supp}\left(f-1\right)$ bounded, and $u$ be a viscosity solution to \eqref{pma1} with
\begin{equation}\label{ut'}
-m_2 \le \frac{u(x,t_2)-u(x,t_1)}{t_2-t_1}\le -m_1,\quad x\in\mathbb{R}^n,\quad t_1\ne t_2,t_1,t_2\le0,
\end{equation}
where $m_1,m_2>0$. Then $u$ is smooth in $\mathbb{R}_{-}^{n+1}\setminus\text{supp}(f-1)$. Moreover, there exist a convex quadratic polynomial $p(x)$ and positive constants $\tau,C$, such that
\[
u(x,t)\equiv p(x)-\tau t,\quad x\in\mathbb{R}^n,t\le t_*,
\]
and for $t_*< t\le0$
\begin{equation}\label{exponentialestimate}
\left(t-t_*\right)^{\frac{i+2j}{2}}e^{\frac{x^TBx}{4(t-t_*)}}\left|D_x^iD_t^j\left( u(x,t)-p(x)+\tau t\right)\right|\le C,\quad |x|\ge C,
\end{equation}
where $p(x):=\frac{1}{2}x^TAx+b\cdot x+c$, $A$ is symmetric positive-definite \(n\times n\) matrix satisfying $\tau\det A=1$, $b\in\mathbb{R}^n$, $c\in\mathbb{R}^1$, $i,j\in\mathbb{N}$ and $B$ is any symmetric positive definite matrix satisfying $B< \tau^{-1} A$ in the matrix sense. Furthermore, for $i=j=0$, there exist constants $C_0,C_1>0$ such that a sharper estimate holds
\begin{equation}\label{better}
	\left(t-t_*\right)^{\frac{n}{2}-2}\left(\tau^{-1}x^TAx\right)e^{\frac{x^TAx-C_0\left|Ax\right|}{4\tau\left(t-t_*\right)}}\left|u(x,t)-p(x)+\tau t\right|\le C_1,\quad |x|\ge C_1.
\end{equation}
\end{theorem}

\

\begin{remark}\label{matrixlimit}
The estimate \eqref{better} identifies the leading quadratic term in the Gaussian exponent as
\begin{equation}\label{gauss}
\frac{x^TAx}{4\tau(t-t_*)}.
\end{equation}

To illustrate the near-optimality of \eqref{better}, consider the case
\[
t_*=-1,\qquad
\operatorname{supp}(f-1)\subset B_2\times[-1,0],
\]
and that $f\geq 1$ in $\mathbb{R}^{n+1}_{-}$, with
\[
f(x,t)\geq e^{(t+1)^\alpha}
\quad\text{in}\quad B_1\times[-1,0],
\]
for some $\alpha\in(0,1)$. Without loss of generality, we assume
\[
A=I,\qquad b=0,\qquad c=0,\qquad \tau=1.
\]
Then for $t_*< t\le0$, there exists a positive constant $c_0$ such that
\begin{equation}\label{optimal}
(t+1)^{\frac{n}{2}-2-\alpha}|x|^{2}e^{\frac{|x|^2+2|x|}{4(t+1)}}\left|u(x,t)-\frac12|x|^2+t\right| \ge c_0
\end{equation}
for sufficiently large $|x|$. Especially, for any $\zeta>0$, there exists $c_0'\in(0,c_0)$ such that
\[
e^{\frac{(1+\zeta)|x|^2}{4(t+1)}}\left|u(x,t)-\frac12|x|^2+t\right|\ge c_0',\quad |x|>>1.
\]
This shows that the leading Gaussian decay rate \eqref{gauss} in \eqref{better} cannot, in general, be improved. This remark will be proved in Section \ref{proof of Theorem 2}. Notice that Bao--Liu \cite{bl25} derived a similar result in Remark 1.3 of their paper. 
\end{remark}

\begin{remark}\label{ancientexistence}
Under the assumptions in Theorem \ref{exponentialpma1}, equation \eqref{pma1} admits a solution; see \cite{zgb21}.
\end{remark}

\begin{remark}
The exponential convergence rate in Theorem \ref{exponentialpma1} is strictly faster than what established in Corollary 1.4 in \cite{yb25}. Actually, for $t_*< t\leq0$, 
\[
e^{-\frac{|x|^2}{4(t-t_*)}} \le e^{-\frac{|x|^2}{-4t_*}}< C|x|^{-s}\le C|(x,t)|_p^{-s},\quad |x|>1.
\]
\end{remark}

\begin{remark}
We remove the $\tilde{C}^2$ assumption of the solution of the previous results \cite{zbw18,yb25} by noticing that the nonlinear perturbation process is valid for viscosity solution and the existence of the following problem still holds:
\[
\left\{\begin{array}{rl}
-w_t\det D_x^2w=1 & \text { in } \mathcal{D}, \\
w=0 & \text { on } \partial_p\mathcal{D},
\end{array}\right.
\]
where $\mathcal{D}$ is the level set of $u$. The earlier papers used the result of Wang-Wang \cite{ww92}, where $u$ is the solution to a Dirichlet problem on a cylinder with $\tilde{C}^2$ boundary value, which imposed a restriction on the regularity assumptions.
\end{remark}

This paper is structured as follows. In the remainder of this section, we introduce key notations. Section \ref{freezeexistence} is devoted to the existence of interior smooth solution to \eqref{pma1} defined on bounded bowl-shaped domain, which will be used in the following analysis of the asymptotic behavior of $u$. In Section \ref{asymptotic},  we derive the smoothness of $u$ outside $\text{supp}(f-1)$ and the preliminary polynomial decay of $u$ at infinity. Section \ref{proof of Theorem 2} contains the proof of Theorem \ref{exponentialpma1} and Remark \ref{matrixlimit}, in which we linearize the equation and apply the fundamental solution estimate of the linear equation to derive the exponential decay.

A subset $\mathcal{D}$ in $\mathbb{R}^{n+1}_-$ is called a bowl-shaped domain if its time slices
\[
\mathcal{D}(t):=\left\{x \in \mathbb{R}^n:(x, t) \in \mathcal{D}\right\}
\] 
are convex for each $t\le0$ and $\mathcal{D}\left(t_1\right) \subset \mathcal{D}\left(t_2\right)$ whenever $t_1 \leq t_2$ with $\mathcal{D}\left(t_2\right)\neq\emptyset$. The parabolic boundary of a bounded bowl-shaped domain $\mathcal{D}$ is given by
\[
\partial_p \mathcal{D}:=\left(\overline{\mathcal{D}}(t_1)\times\{t_1\}\right)\cup  \bigcup_{t \le0}(\partial \left(\mathcal{D}(t)\right) \times\{t\}),
\]
where $t_1:=\inf\{t\le0:(x,t)\in \mathcal{D}\}$. For $\delta>0$ and $(x_0,t_0)\in\mathbb{R}^{n+1}_-$ we denote
\[
E_{\delta}(x_0,t_0):=\{(x,t)\in\mathbb{R}^{n+1}_-:\frac{1}{2}|x-x_0|^2-(t-t_0)< \delta^2,\quad t\le t_0 \},\quad E_{\delta}:=E_{\delta}(0,0),
\]
\[
\mathcal{E}_{\delta}(x_0,t_0):=\{(x,t)\in\mathbb{R}^{n+1}_-:|x-x_0|< \delta,0\leq t_0-t\leq\delta^2 \},\quad \mathcal{E}_{\delta}:=\mathcal{E}_{\delta}(0,0).
\]

$\Delta_x:=\sum\limits_{i=1}^{n}D^2_{x_ix_i}$ is the Laplacian with respect to $x$ variable. For an invertible matrix $M$, its ‌inverse‌ is written as $\left(M^{ij}\right)$. 

We assume that $f$ satisfies the uniform bounds $\lambda\le f\le \Lambda$ in $\mathbb{R}^{n+1}_-$ for constants $\lambda,\Lambda>0$. For $\alpha\in(0,1)$ and a function $f$ defined on $\mathcal{D}\subset\mathbb{R}^{n+1}$, denote the seminorm
\[
[f]_{\tilde{C}^\alpha\left(\overline{\mathcal{D}}\right)}:=\sup\limits_{X_1,X_2\in \mathcal{D}}\frac{\left|f\left(X_1\right)-f\left(X_2\right)\right|}{\left|X_1-X_2\right|_p^\alpha}.
\]
For $\beta\in(0,2)$, define
\[
\langle f\rangle_{\tilde{C}^\beta\left(\overline{\mathcal{D}}\right)}:=\sup_{\substack{(x,t_1),(x,t_2)\in \mathcal{D}\\t_1\ne t_2}}\frac{\left|f\left(x,t_1\right)-f\left(x,t_2\right)\right|}{\left|t_1-t_2\right|^{\frac{\beta}{2}}}.
\]
For $m\in\mathbb{N}$ and $f\in \tilde{C}^m\left(\overline{\mathcal{D}}\right)$, define the norm
\[
\left\|f\right\|_{\tilde{C}^{m,\alpha}\left(\overline{\mathcal{D}}\right)}:=\left\|f\right\|_{\tilde{C}^m\left(\overline{\mathcal{D}}\right)}+\sum_{\substack{i+2j=m\\i,j\in\mathbb{N}}}[D_x^iD_t^jf]_{\tilde{C}^\alpha\left(\overline{\mathcal{D}}\right)}+\sum_{\substack{i+2j=m-1\\i,j\in\mathbb{N}}}\left\langle D_x^iD_t^jf\right\rangle_{\tilde{C}^{\alpha+1}\left(\overline{\mathcal{D}}\right)},
\]
where
\[
\left\|f\right\|_{\tilde{C}^m\left(\overline{\mathcal{D}}\right)}:=\sum_{\substack{i+2j\le m\\i,j\in\mathbb{N}}}\left\|D_x^iD_t^jf\right\|_{\tilde{C}^0\left(\overline{\mathcal{D}}\right)}.
\]

The definition of a viscosity solution to the parabolic Monge--Amp\`ere equation can be found in \cite{ww92}. For completeness we present it as follows:

\begin{definition}[\textbf{viscosity solution}]\label{def}
We say that, a continuous function $u$, convex in $x$, is a viscosity subsolution (supersolution) to $-u_t\det D_x^2u=f$ in a domain $\mathcal{D}\subset\mathbb{R}^{n+1}$, whenever $(x_0,t_0)\in \mathcal{D}$ and $\psi\in \tilde{C}^2\left(\mathcal{D}\right)$ (when we consider the supersolution, we only consider $\psi$ with $D_x^2\psi\ge0$) satisfy $(u-\psi)(x,t)\le(\ge)(u-\psi)(x_0,t_0)$ for any $(x,t)\in \mathcal{D}\cap\{t\le t_0\}$, we must have 
\[
\left(-\psi_t\det D_x^2\psi\right)(x_0,t_0)\ge (\le)f(x_0,t_0).
\] 
\end{definition}

\quad

\section{Existence of Interior Smooth Solution}\label{freezeexistence}

The main result of this section is the existence of solution to the parabolic Monge--Amp\`ere equation defined on a bowl-shaped domain. The bowl-shaped domain is defined by a p-convex function: Let $\Phi$ be a p-convex function in $\mathbb{R}^{n+1}_-$ satisfying
\begin{equation}\label{phit'}
-m_2(t_2-t_1) \le \Phi(x,t_2)-\Phi(x,t_1)\le -m_1(t_2-t_1),\quad x\in\mathbb{R}^n,t_1\le t_2\le0,
\end{equation}
and
\begin{equation}\label{phieq}
\lambda\le -\Phi_t\det D_x^2\Phi\le \Lambda\quad \text{in}\quad \mathbb{R}^{n+1}_-
\end{equation}
in the viscosity sense, where $m_1,m_2,\lambda,\Lambda$ are positive constants. Let 
\[
\mathcal{D}:=\left\{(x,t)\in\mathbb{R}^{n+1}_-:\Phi(x,t)<0\right\},
\]
which is a bounded bowl-shaped domain. We name
\[
t_\mathcal{D}:=\inf\{t:(x,t)\in\mathcal{D}\}.
\]
For $\epsilon>0$ small, we denote the bottom-truncated bowl-shaped domain
\[
\mathcal{D}_\epsilon:=\{(x,t)\in\mathcal{D}:t>t_\mathcal{D}+\epsilon\}.
\]

We state the existence result as follows.

\begin{theorem}\label{freezeexist}
Let $f\in\tilde{C}^\infty\left(\mathcal{D}\right)\cap \tilde{C}^0\left(\overline{\mathcal{D}}\right)$ be a positive function. Then there exists a unique solution $u\in \tilde{C}^\infty\left(\mathcal{D}\right)\cap \tilde{C}^0\left(\overline{\mathcal{D}}\right)$ solving
\begin{equation}\label{iss}
\left\{\begin{array}{rl}
-u_t\det D_x^2u=f & \text { in } \mathcal{D}, \\
u=0 & \text { on } \partial_p\mathcal{D}.
\end{array}\right.
\end{equation}
\end{theorem}

\begin{proof}
The uniqueness follows from Lemma 2.5 in \cite{zgb21}. For the existence, we first consider the case for $f\in\tilde{C}^{2+\alpha}\left(\overline{\mathcal{D}}\right)$  and $\Phi\in\tilde{C}^{4+\alpha}\left(\mathbb{R}^{n+1}_-\right)$ satisfying 
\begin{equation}\label{Phitwosided}
C_1I\le D_x^2\Phi\le C_2I
\end{equation}
for constants $C_1,C_2>0$. Define the function
\[
f_\epsilon(x,t):=\psi\left(\frac{t-t_\epsilon}{\epsilon}\right)f(x,t)+\left(1-\psi\left(\frac{t-t_\epsilon}{\epsilon}\right)\right)\left(-\Phi_t\det D_x^2\Phi\right)\left(x,t_\epsilon\right),
\]
where $\psi\in C^\infty(\mathbb{R})$ satisfies that 
\[
\left\{\begin{array}{rl}
\psi(s)=0 & \text { for } s\in[0,1], \\
\psi(s)=1 & \text { for } s\in[2,\infty).
\end{array}\right.
\]
Notice that $f_\epsilon\in\tilde{C}^{2+\alpha}\left(\overline{\mathcal{D}_\epsilon}\right)$ and
\[
f_\epsilon\ge C^{-1},
\]
where $C>1$ is a constant independent of $\epsilon$. It follows from Theorem 15.26 in \cite{l96} that there exists $v_\epsilon\in \tilde{C}^{2+\alpha}\left(\overline{\mathcal{D}_\epsilon}\right)$ solving
\[
\left\{\begin{array}{rl}
-D_tv_\epsilon\det D_x^2v_\epsilon=f_\epsilon & \text { in } \mathcal{D}_\epsilon, \\
v_\epsilon=\Phi & \text { on } \partial_p\mathcal{D}_\epsilon.
\end{array}\right.
\]
By construction, \(f_\varepsilon\) satisfies the compatibility condition at the corner.

It follows from \eqref{phieq} and the maximum principle that
\begin{equation}\label{vepsilon}
C\Phi\le v_\epsilon\le C^{-1}\Phi
\end{equation}
where $C>1$ is a constant independent of $\epsilon$. Thus the derivative estimates hold :
\begin{equation}\label{vepsilontestiamte}
C^{-1}\le -D_tv_\epsilon\le C,\quad\text{on}\quad \partial_p\mathcal{D}_\epsilon\cap\{t>t_\mathcal{D}+\epsilon\}
\end{equation}
\begin{equation}\label{dxvepsilonestiamte}
\left|D_xv_\epsilon\right|\le C, \quad\text{on}\quad \partial_p\mathcal{D}_\epsilon\cap\{t>t_\mathcal{D}+\epsilon\}
\end{equation}
where $C$ is independent of $\epsilon$. In addition the above two estimates are still valid on $\{t=t_\mathcal{D}+\epsilon\}$. Actually on $\{t=t_\mathcal{D}+\epsilon\}$, there is $v_\epsilon=\Phi$. Then the estimate for $D_xv_\epsilon=D_x\Phi$ follows directly from the estimate \eqref{Phitwosided} and the fact that there must be a stationary point of $\Phi$ in $\mathcal{D}\left(t_\mathcal{D}+\epsilon\right)$. While $-D_tv_\epsilon$'s two-sided estimate can be derived from \eqref{Phitwosided} and the relation
\[
-D_tv_\epsilon=\frac{f_\epsilon}{\det D_x^2\Phi}\quad\text{on}\quad \mathcal{D}\left(t_\mathcal{D}+\epsilon\right)
\]  

The convexity of $u$ in $x$ variable implies that 
\[
\left\|D_xv_\epsilon\right\|_{\tilde{C}^0\left(\overline{\mathcal{D}_\epsilon}\right)}\le C.
\]
Following the techniques in the proof of Lemma 2.2 in \cite{ww92}, we get that
\[
C^{-1}\le -D_tv_\epsilon\le C\quad\text{in}\quad\mathcal{D}_\epsilon
\]
where $C>1$ is a constant independent of $\epsilon$. Notice that although $D_tf_\epsilon$ blows up as $\epsilon\rightarrow0$, the techniques in Lemma 2.2 in \cite{ww92} avoided the appearance of $\epsilon$ in the final estimate. Applying the Pogorelov-type estimates (see the second part of Thereom 3.3 in \cite{ww92}), we obtain that
\begin{equation}\label{tpogorelov}
-v_\epsilon(t-t_\epsilon)\left|D_x^2v_\epsilon\right|\le C \quad \text{in} \quad \mathcal{D}_\epsilon,
\end{equation}
where the constant $C$ is independent of $\epsilon$. While \eqref{phit'} gives that
\begin{equation}\label{-Philow}
-\Phi\left(X\right)\ge m_1\text{dist}_p\left(X,\partial_p\mathcal{D}\right)^2\ge m_1\text{dist}_p\left(X,\partial_p\mathcal{D}_\epsilon\right)^2.
\end{equation}
Combining \eqref{vepsilon} and \eqref{-Philow} yields that
\[
\begin{aligned}
v_\epsilon(t-t_\epsilon)&\le v_\epsilon\text{dist}_p\left(X,\partial_p\mathcal{D}_\epsilon\right)^2\\
&\le C^{-1}\Phi\text{dist}_p\left(X,\partial_p\mathcal{D}_\epsilon\right)^2\\
&\le -C^{-1}m_1\text{dist}_p\left(X,\partial_p\mathcal{D}_\epsilon\right)^4.
\end{aligned}
\]
Thus from \eqref{tpogorelov}
\[
\left|D_x^2v_\epsilon\left(X\right)\right|\le C\text{dist}_p\left(X,\partial_p\mathcal{D}_\epsilon\right)^{-4},
\]
where $C$ is a constant independent of $\epsilon$. Untill now we have derived the global estimates of $v_\epsilon,D_xv_\epsilon,D_tv_\epsilon$ and the interior estimate of $D_x^2v_\epsilon$. 

Using Evans--Krylov type estimates (see Theorem 2.3 in \cite{gh98}) and Schauder estimates (see Theorem 4.28 in \cite{l96}), we get that
\[
\left\|v_\epsilon\right\|_{\tilde{C}^{4+\beta}\left(\overline{\mathcal{D}'}\right)}\le C\left(\text{dist}_p\left(\mathcal{D}',\partial_p\mathcal{D}_\epsilon\right)\right)
\]
for $\mathcal{D}'\subset\subset\mathcal{D}_\epsilon$, where $\beta\in(0,1)$ is a constant. For every fixed set $\mathcal{D}'\subset\subset\mathcal{D}$, we can choose $\epsilon$ small enough such that $\mathcal{D}'\subset\subset\mathcal{D}_\epsilon$ with
\[
\text{dist}_p\left(\mathcal{D}',\partial_p\mathcal{D}_\epsilon\right)\ge\frac{\text{dist}_p\left(\mathcal{D}',\partial_p\mathcal{D}\right)}{2}.
\]
Therefore
\[
\left\|v_\epsilon\right\|_{\tilde{C}^{4+\beta}\left(\overline{\mathcal{D}'}\right)}\le C\left(\text{dist}_p\left(\mathcal{D}',\partial_p\mathcal{D}_\epsilon\right)\right)\le C\left(\text{dist}_p\left(\mathcal{D}',\partial_p\mathcal{D}\right)\right),
\]
where $C$ is a constant independent of $\epsilon$. 

By a diagonal subsequence argument, there exists $v\in\tilde{C}^{4+\beta}\left(\mathcal{D}\right)$ solving
\[
\left\{\begin{array}{rl}
-v_t\det D_x^2v=f & \text { in } \mathcal{D}, \\
v=0 & \text { on } \partial_p\mathcal{D}.
\end{array}\right.
\]
By the two-sided estimate \eqref{vepsilon}, there is
\[
C\Phi\le v\le C^{-1}\Phi,
\]
leading to the global continuity $v\in \tilde{C}^0\left(\overline{\mathcal{D}}\right)$. Hence $v\in \tilde{C}^0\left(\overline{\mathcal{D}}\right)\cap\tilde{C}^{4+\beta}\left(\mathcal{D}\right)$.

We next remove the regularity assumption on \(\Phi\) by approximation. We approximate $\Phi$ by
\[
\Phi_\delta(x,t):=-\mkern-19mu\int^t_{t-\delta^2}-\mkern-19mu\int^{\tau}_{\tau-\delta^2}\int_{B_\delta}\Phi(x-y,s)\eta_\delta(y)dydsd\tau+\frac{\delta}{2}|x|^2,
\] 
where $\eta_\delta(y):=\delta^{-n}\eta\left(\delta^{-1}y\right)$ and $\eta$ is the classical mollifier. Notice that $\Phi_\delta\in\tilde{C}^{4+\alpha}\left(\mathbb{R}^{n+1}_-\right)$ for any $\alpha\in(0,1)$ and 
\[
C_1\left(\delta\right)I\le D_x^2\Phi_\delta\le C_2\left(\delta\right)I,
\]
where $C_1\left(\delta\right),C_2\left(\delta\right)$ are two positive constants. Notice that although these two constants depend on $\delta$, we only need to derive the existence and thus this kind of dependence will not influence the following estimates. Define $C(\delta)\in\mathbb{R}$ and
\[
\mathcal{D}^\delta:=\left\{(x,t)\in\mathbb{R}^{n+1}_-:\Phi_\delta<C(\delta)\right\}
\]
such that $\mathcal{D}^\delta\subset\mathcal{D}$ and $\mathcal{D}^\delta\rightarrow\mathcal{D}$ as $\delta\rightarrow0$ in the Hausdorff sense. Following the above routine for smooth $\Phi$, there exists $u^{(\delta)}\in \tilde{C}^0\left(\overline{\mathcal{D}^\delta}\right)\cap\tilde{C}^{4+\beta}\left(\mathcal{D}^\delta\right)$ solving
\begin{equation}\label{udelta}
\left\{\begin{array}{rl}
-u_t^{(\delta)}\det D_x^2u^{(\delta)}=f & \text { in } \mathcal{D}^\delta, \\
u^{(\delta)}=0 & \text { on } \partial_p\mathcal{D}^\delta.
\end{array}\right.
\end{equation}
Fix $\tilde{\mathcal{D}}\subset\subset\mathcal{D}$. Then for $\delta$ small enough there is $\tilde{\mathcal{D}}\subset\subset\mathcal{D}^\delta$ and
\[
\text{dist}_p\left(\tilde{\mathcal{D}},\partial_p\mathcal{D}^\delta\right)\ge\frac{\text{dist}_p\left(\tilde{\mathcal{D}},\partial_p\mathcal{D}^\delta\right)}{2}.
\]
Applying the Pogorelov-type estimates (see the first part of Thereom 3.3 in \cite{ww92}), Evans--Krylov type estimates and Schauder estimates gives that 
\[
\left\|u^{(\delta)}\right\|_{\tilde{C}^{4+\gamma}\left(\overline{\tilde{\mathcal{D}}}\right)}\le C\left(\text{dist}_p\left(\tilde{\mathcal{D}},\partial_p\mathcal{D}^\delta\right)\right)\le C\left(\text{dist}_p\left(\tilde{\mathcal{D}},\partial_p\mathcal{D}\right)\right).
\]
for some $\gamma\in(0,1)$, which is universal for $\delta$. Applying the diagonal subsequence argument again, there exists $u\in\tilde{C}^{4+\gamma}\left(\mathcal{D}\right)$, which is the solution to \eqref{iss}. Combining the comparison principle and \eqref{phieq} implies that for a constant $C>1$
\[
C\Phi\le u\le C^{-1}\Phi\quad \text{in}\quad  \mathcal{D}.
\]
The global continuity $u\in\tilde{C}^0\left(\overline{\mathcal{D}}\right)$ follows then.

To prove $u\in\tilde{C}^\infty\left(\mathcal{D}\right)$, we just need to furthermore mollify $\Phi$ (in $t$ variable by taking Steklov average more times) to get for any $k\in\mathbb{N}$ and $k\ge4$ that $\Phi_\delta\in\tilde{C}^{k+\alpha}\left(\mathbb{R}^{n+1}_-\right)$. It follows from Schauder estimates that there exists solution 
\[
u^{(\delta)}\in\tilde{C}^0\left(\overline{\mathcal{D}^\delta}\right)\cap\tilde{C}^{k+\beta}\left(\mathcal{D}^\delta\right)
\]
solving \eqref{udelta}. Correspondingly there is $u\in\tilde{C}^{k+\gamma}\left(\mathcal{D}\right)$. From the arbitrariness of $k$ and the uniqueness of the solution, we have that $u\in\tilde{C}^\infty\left(\mathcal{D}\right)$.
\end{proof}

\begin{remark}
In Reye's doctoral thesis \cite{r86}, the existence of interior $\tilde{C}^{2+\alpha}$ solution to a parabolic Monge--Amp\`ere equation with more general right-hand side was derived. The proof of Theorem \ref{freezeexist} takes a different approach, which refers \cite{ww92}.

In Wang-Wang's paper \cite{ww92}, they obtained the existence of interior smooth solution to
\begin{equation}\label{freezecoefficient}
\left\{\begin{array}{rl}
-w_t\det D_x^2w=f & \text { in } \mathcal{D}, \\
w=0 & \text { on } \partial_p\mathcal{D}.
\end{array}\right.
\end{equation}
There $f$ is a constant, $\mathcal{D}$ is the level set of $u$, and $u$ is the solution to a Dirichlet problem on a cylinder with $\tilde{C}^2$ boundary value. In our result, we add the result from Lieberman \cite{l96} (Theorem 15.26) to derive the existence for more general $\Phi$.
\end{remark}

\quad

\section{Smoothness and Rough Asymptotic Behaviour of $u$} \label{asymptotic}

We first establish a lemma showing that, for each fixed time \(t_0\), the spatial function \(u(\cdot,t_0)\) satisfies an elliptic Monge--Amp\`ere inequality with uniformly positive upper and lower bounds on its right-hand side.

\begin{lemma}\label{ema}
The following equation holds in the viscosity sense:
\[
m_2^{-1}f\le \det D_x^2u(\cdot,t_0)\le m_1^{-1}f\quad\text{in}\quad\mathbb{R}^n,
\]
where $t_0\in(-\infty,0]$ is arbitrary. 
\end{lemma}

\begin{proof}
We prove the first inequality and the second is similar. Actually, when fixing $t=t_0$, take any $\psi=\psi(x)\in C^2\left(\mathbb{R}^n\right)$ satisfying at a point $x_0\in\mathbb{R}^n$, $(u-\psi)(x)\le(u-\psi)(x_0)$ holds for any $x\in\mathbb{R}^n$. Denote
\[
\tilde{\psi}(x,t):=\psi(x)-m_2t.
\]
It follows from \eqref{ut'} that for $t_1\le t_2\le t_0$
\[
\tilde{\psi}(x_0,t_2)-\tilde{\psi}(x_0,t_1)=-m_2(t_2-t_1)\le u(x_0,t_2)-u(x_0,t_1),
\]
implying that
\[
(u-\tilde{\psi})(x,t)\le(u-\tilde{\psi})(x_0,t_0)
\]
Then by the definition
\[
-\left(\tilde{\psi}_t\det D_x^2\tilde{\psi}\right)(x_0,t_0)\ge f(x_0,t_0),
\]
which gives that
\[
\det D_x^2\psi(x_0,t_0)\ge m_2^{-1}f(x_0,t_0).
\]
The lemma follows from the definition of elliptic Monge--Amp\`ere equation.
\end{proof}

Based on the above results, we can derive the smoothness of $u$. 

\begin{proof}[Proof of smoothness in Theorem \ref{exponentialpma1}]
Actually, let $(x_0,t_0)\in\mathbb{R}_{-}^{n+1}\setminus\text{supp}(f-1)$. By subtracting a linear function in $x$, we assume that 
\[
u\ge u(x_0,t_0)=0\quad \text{in} \quad \mathbb{R}_{-}^{n+1}.
\] 
We name
\[
Q_{H}:=\left\{(x, t) \in \mathbb{R}_{-}^{n+1}: u(x, t)<H,t\le t_0\right\},\quad Q_{H}(t):=\left\{x \in \mathbb{R}^{n}: u(x, t)<H\right\}
\]
for $H>0$ and $t\le0$. From Proposition 2.8 in \cite{cl03} and Lemma \ref{ema}, $Q_{H}(t_0)$ is bounded. Considering \eqref{ut'}, we get that $Q_{H}$ is bounded. Combining Theorem 1 in \cite{c90}, Lemma \ref{ema} and \eqref{ut'}, we have that
\[
\{(x,t)\in Q_H:u(x,t)=0\}=\{(x_0,t_0)\}.
\]
Thus by taking $H>0$ small enough, $Q_H\subset\mathbb{R}_{-}^{n+1}\setminus\text{supp}(f-1)$. It follows from Theorem \ref{freezeexist} and the uniqueness of the solution that $u\in \tilde{C}^\infty(Q_H)$. Since \((x_0,t_0)\) was arbitrary, \(u\) is smooth outside \(\operatorname{supp}(f-1)\).
\end{proof}

Next we use the nonlinear perturbation method to establish the asymptotic behavior of $u$ at infinity. The whole process is similar to that in \cite{zbw18}. However, we have claimed that the $\tilde{C}^2$ regularity assumption can be removed. Thus we present the main steps of the proof. 

By appropriate normalization, we assume that
\[
u\ge u(0_n,0)=0\quad \text{in} \quad \mathbb{R}_{-}^{n+1}.
\]
From Proposition 2.8 in \cite{cl03}, $Q_H(0)$ is guaranteed to be bounded. Let $E$ be the ellipsoid of minimum volume containing $Q_{H}(0)$, centered at the center of mass of $Q_{H}(0)$. Applying John's Lemma (see Theorem 1.8.2 in \cite{g16}), there exist an affine transformation 
\[
A_Hx:=a_{H} x+b_{H}
\]
with $\operatorname{det} a_{H}=1$, $b_H\in \mathbb{R}^n$ and $R=R(H)>0$ such that
\begin{equation}\label{john}
A_H(E)=B_R,\quad B_{\alpha_nR}\subset A_H\left(Q_{H}(0)\right)\subset B_R,
\end{equation}
where $\alpha_n:=n^{-\frac{3}{2}}$. By Lemma 3.1 in \cite{gh98}, there exist positve constants $\epsilon_0,\epsilon_1,\epsilon_2$ depending on $n,m_1,m_2$ such that for every $H>0$, the transformed domain satisfies
\begin{equation}\label{normalization1}
B_{\epsilon_0R}\times\left(-\epsilon_1H,0\right]\subset \begin{pmatrix}A_H &0_n\\0_n'&1\end{pmatrix}Q_{H} \subset B_R\times\left(-\epsilon_2H,0\right].
\end{equation}
Combined with \eqref{normalization1}, we can apply the comparison principle as in the proof of Proposition 3.1 in \cite{zbw18} to derive that there exists a constant $C>1$ depending only on $n,m_1,m_2,\lambda,\Lambda$, such that for every $H>0$
\begin{equation}\label{hr}
C^{-1}\le HR^{-2}\le C.
\end{equation}
Define
\[
\Gamma_H(x,t):=\begin{pmatrix}R^{-1}a_H &0_n\\0_n'&R^{-2}\end{pmatrix}\left(x,t\right),\quad Q_H^{*}:=\Gamma_H(Q_H).
\]
Then combining Lemma \ref{ema}, we can prove the following estimate for $Q_H^{*}$ as in the proof of Proposition 3.2 in \cite{zbw18}: there exist positive constants $\epsilon_0',\epsilon_1',\epsilon_2'$ depending only on $n,m_1,m_2,\lambda,\Lambda$, such that for every $H>0$
\begin{equation}\label{parabolic case level set}
B_{\epsilon_0'}\times\left(-\epsilon_1',0\right]\subset Q_H^{*}\subset B_2\times\left(-\epsilon_2',0\right].
\end{equation}
Define the rescaled solution
\[
u_H\left(y,s\right):=R^{-2}u\left(\Gamma_{H}^{-1}\left(y,s\right)\right),\quad (y,s)\in Q_H^{*},
\]
which satisfies the normalized problem:
\[
\left\{\begin{array}{ll}
-u_{H,s} \operatorname{det} D_y^{2} u_H=f\circ\Gamma_{H}^{-1} & \text { in } Q_{H}^{*}, \\
u_H=HR^{-2}  & \text { on } \partial_{p} Q_{H}^{*}.
\end{array}\right.
\]
with $m_1 \leq -u_{H,s} \leq m_2$. It follows from Theorem \ref{freezeexist} that there exists uniquely a parabolically convex solution $\overline{\xi}\in \tilde{C}^0(\overline{Q_H^{*}})\cap \tilde{C}^{\infty}(Q_H^{*})$ to the problem
\[
\left\{\begin{array}{ll}
-\overline{\xi}_{s} \operatorname{det} D_y^{2} \overline{\xi}=1 & \text { in } Q_{H}^{*}, \\
\overline{\xi}=HR^{-2} & \text { on } \partial_{p} Q_{H}^{*}, \\
\end{array}\right.
\]
where we have $C^{-1} \leq -\overline{\xi}_{s} \leq C$ for a constant $C>1$ independent of $H$. Then by Lemma 4.1 in \cite{zbw18}, there exist positive constants $\gamma\in(0,1)$ and $C$ depending only on $n,m_1,m_2,\lambda,\Lambda$, such that for $R>1$
\[
\left\|u_H-\overline{\xi}\right\|_{C^0\left(\overline{Q_H^*}\right)}\le CR^{-\frac{n+2}{n+1}}.
\]
Following the methods of proving Corollary 1.4 in \cite{yb25}, we obtain:

\begin{prop}\label{primaryasymptotic}
There exist a positive-definite symmetric \(n\times n\) matrix $A$, a positive constant $\tau$ with $\tau\det A=1$, $b\in\mathbb{R}^n$, $c\in\mathbb{R}$ such that
\[
u(x,t)\equiv -\tau t+\frac12 x'Ax+b\cdot x+c \quad \text{for}\quad x\in\mathbb{R}^n,t\le t_*.
\]
There $\tau,A$ satisfy 
\[
m_1\le\tau\le m_2,\quad C^{-1}I\le A\le CI,
\]
where $C>1$ is a constant depending only on $n,m_1,m_2,\lambda,\Lambda,\sup\limits_{B_1}u(\cdot,0)$. Moreover, for every $\gamma>0$ and $i,j\in\mathbb{N}$, there exists a constant $C_\gamma>1$ depending only on $n,m_1,m_2,\lambda,\Lambda,\sup\limits_{B_1}u(\cdot,0),\gamma,i,j$, such that for $t\in[t_*,0]$
\[
\left|D_x^iD_t^j\left(u(x,t)+\tau t-\frac12 x'Ax-b\cdot x-c \right)\right|\le C_\gamma|(x,t)|_p^{-\gamma-i-2j}\quad \text{for}\quad |x|\ge C_\gamma.
\]
\end{prop}

\quad

\section{Proof of Theorem \ref{exponentialpma1}} \label{proof of Theorem 2}

Without loss of generality, we assume $A=I$, $\tau=1$, $b=0_n$, $c=0$. We denote
\[
\eta(x,t):=u(x,t)-\frac12|x|^2+t.
\]
Then for $C>1$, there is by Proposition \ref{primaryasymptotic}
\begin{equation}\label{etaestimate}
\left|\eta(x,t)\right|\le C|(x,t)|_p^{-\gamma} \quad \text{for}\quad |(x,t)|_p\ge C.
\end{equation}

In order to investigate the bahavior of $u$ in $\mathbb{R}^n\times [t_*,0]$, we first establish a cutoff modification lemma, from which we may assume $u\in \tilde{C}^m\left(\mathbb{R}_{-}^{n+1}\right)$ for any $m\in\mathbb{N}$ when we only consider the behavior of $u$ at infinity. This modification allows us to apply Gaussian bounds for the fundamental solution.

\begin{lemma}\label{smooth}
Let $u$ be the solution in Theorem \ref{exponentialpma1}. Let $\epsilon>0$ and $m\in\mathbb{N}$ with $m\ge3$. Then there exist $R>0$ depending on $m,\epsilon$ and $\tilde{u}\in \tilde{C}^m\left(\mathbb{R}^{n+1}_-\right)$ satisfying 
\begin{equation}\label{epsilonerror}
\left\{\begin{array}{ll}
\tilde{u}\equiv u & |x|\ge R+1, \\
\tilde{u}=\frac12|x|^2-t & |x|\le R, \\
\left|D_x^iD_t^j\left(\tilde{u}-\frac12|x|^2+t\right)\right|<\epsilon & |x|\in[R,R+1],
\end{array}\right.
\end{equation}
where $t\in(-\infty,0]$, $i,j\in N$ and $i+2j\leq m$.
\end{lemma}

\begin{proof}
Define a smooth cutoff function $\tilde{\eta}=\tilde{\eta}(s)$ satisfying
\[
\left\{\begin{array}{ll}
\tilde{\eta}\equiv1 & s\ge R+1, \\
\tilde{\eta}\equiv0 & 0\le s\le R, \\
\left|\tilde{\eta}'\right|\le2 & R\le s\le R+1,
\end{array}\right.
\]
where $R>0$ is a constant to be determined. Define the space-time cutoff function $\hat{\eta}(x,t):=\tilde{\eta}\left(|x|\right)$. The desired regularized function is then constructed as
\[
\tilde{u}:=\hat{\eta} u + \left(1-\hat{\eta}\right)\left(\frac12|x|^2-t\right)=u+\left(1-\hat{\eta}\right)\left(\frac12|x|^2-t-u\right).
\]

It remains to establish estimate \eqref{epsilonerror}. A direct computation gives
\[
D_t\tilde{u}=D_tu+D_t\left(1-\hat{\eta}\right)\left(\frac12|x|^2-t-u\right)+\left(1-\hat{\eta}\right)D_t\left(\frac12|x|^2-t-u\right),
\]
\[
\begin{aligned}
D_x^2\tilde{u}&=D_x^2u+D_x^2\left(1-\hat{\eta}\right)\left(\frac12|x|^2-t-u\right)+\left(1-\hat{\eta}\right)D_x^2\left(\frac12|x|^2-t-u\right)\\
&\quad+D_x\left(1-\hat{\eta}\right)\otimes D_x\left(\frac12|x|^2-t-u\right)+D_x\left(\frac12|x|^2-t-u\right)\otimes D_x\left(1-\hat{\eta}\right),
\end{aligned}
\]
where for $x,y\in\mathbb{R}^n$, we denote $x\otimes y$ as the matrix $\left(x_iy_j\right)$. Then \eqref{epsilonerror} follows from Proposition \ref{primaryasymptotic} by taking $R>0$ large enough.
\end{proof}

By Lemma \ref{smooth}, there exists $\tilde{u}\in\tilde{C}^m\left(\mathbb{R}^{n+1}_-\right)$ such that $u=\tilde{u}$ for $|x|>R+1$, where $R$ is a large positive constant. Notice that from \eqref{epsilonerror}, the modificated solution $\tilde{u}$ is still strictly p-convex in $\mathbb{R}^{n+1}_-$. Then the function
\[
\tilde{f}:=-\tilde{u}_t\det D^2_x\tilde{u}\in\tilde{C}^{m-2}\left(\mathbb{R}^{n+1}_-\right)
\] 
possess a positive lower bound in $\mathbb{R}^{n+1}_-$. 

On the other hand, because $u\equiv\frac12|x|^2-t$ for $t\le t_*$, the modificated solution $\tilde{u}$ with certain construction 
\[
\hat{\eta} u + \left(1-\hat{\eta}\right)\left(\frac12|x|^2-t\right), 
\]
still satisfies that for $t\le t_*$
\[
\tilde{u}\equiv\frac12|x|^2-t.
\]
Thus $\tilde{\eta}:=\tilde{u}-\frac12|x|^2+t$ satisfies
\begin{equation}\label{modifyidentity}
\tilde{\eta}\equiv0,\quad t\le t_*.
\end{equation}

For brevity, we still denote $\tilde{u},\tilde{f},\tilde{\eta}$ by $u,f,\eta$. 

Consider a linear parabolic operator
\[
L:=D_t-a_{ij}D_{x_ix_j},
\]
where 
\[
a_{ij}:=-\frac{\int_0^1\left( sD_x^2 \eta+I\right)^{ij}ds}{\int_0^1\left(  sD_t\eta-1 \right)^{-1}ds},\quad g:=\frac{\ln \left(f\left(x,t\right)\right)}{\int_0^1\left(  sD_t\eta-1 \right)^{-1}ds}.
\] 
$\eta$ satisfies the Cauchy problem
\begin{equation}\label{tildeeta}
\left\{\begin{array}{ll}
L\eta=g & \text { in } \mathbb{R}^n\times\left(t_*,0\right], \\
\eta\equiv0 & \text { on } \mathbb{R}^n\times\left\{t=t_*\right\}.
\end{array}\right.
\end{equation}
Notice that $g$ is supported in $B_{R+1}\times\left[t_*,0\right]$, where $R$ is the constant in Lemma \ref{smooth}. To utilize the fundamental solution's estimate, we prove another lemma on $a_{ij}$.

\begin{lemma}\label{aij}
For any $m\in \mathbb{N}^+$, there exists a constant $C>0$ depending only on $n,m_1,m_2,\lambda,\Lambda,\sup\limits_{B_1}u(\cdot,0),m$, such that
\[
\sum\limits_{k,l\in\mathbb{N},k+2l\le m}\left\|D_x^kD_t^l\left(a_{ij}-\delta_{ij}\right)\right\|_{\tilde{C}^\alpha\left(\mathbb{R}^{n+1}_-\right)}\le C.
\]
\end{lemma}

\begin{proof}
Considering the definition of $a_{ij}$, we only need to prove that
\begin{equation}\label{heta}
\sum\limits_{k,l\in\mathbb{N},k+2l\le m+2}\left\|D_x^kD_t^l\eta\right\|_{\tilde{C}^\alpha\left(\mathbb{R}^{n+1}_-\right)}\le C.
\end{equation}
We assume that $f\equiv1$ for $|(x,t)|_p\ge \overline{C}$ for a positive constant $\overline{C}$. Define $\mathcal{R}:=|(x,t)|_p$. For $\mathcal{R}\ge 2\overline{C}$, define 
\[
\eta_\mathcal{R}\left(y,s\right):=\frac{4}{\mathcal{R}^2}\eta\left(x+\frac{\mathcal{R}}{4}y,t+\frac{\mathcal{R}^2}{16}s\right).
\]
Following the proof of Proposition 4.1 in \cite{yb25}, we obtain that there exist constants $\overline{C}'>2\overline{C}$ and $\alpha\in(0,1)$, such that
\[
\left\|D_y^kD_s^l\eta_\mathcal{R}\right\|_{\tilde{C}^\alpha\left(\overline{E_{\frac{1}{2}}}\right)}\le \overline{C}'\quad \text{for}\quad \mathcal{R}\ge \overline{C}',
\]
where $k,l\in \mathbb{N}$ and $k+2l\le m+2$. Thus for $\mathcal{R}\ge \overline{C}'$
\[
\left\|D_x^kD_t^l\eta\right\|_{\tilde{C}^\alpha\left(\overline{E_{\frac{\mathcal{R}}{8}}\left(x,t\right)}\right)}\le C|(x,t)|_p^{2-k-2l-\alpha}\le C.
\]
Let $(x,t)\in\mathbb{R}^{n+1}_-\setminus\overline{E_{\overline{C}'}}$ and $(y,s)\in \mathbb{R}^{n+1}_t\setminus\overline{E_{\frac{\mathcal{R}}{8}}\left(x,t\right)}$ be arbitrary. Then
\[
\frac{\left|D_x^kD_t^l\eta(x,t)-D_x^kD_t^l\eta(y,s)\right|}{\left|(x,t)-(y,s)\right|_p^\alpha}\le C\mathcal{R}^{-\alpha}\left\|D_x^kD_t^l\eta\right\|_{C^0\left(\mathbb{R}^{n+1}_-\setminus E_{\overline{C}'}\right)}\le C.
\]
Thus we arrived at that 
\begin{equation}\label{exterior}
\left\|D_x^kD_t^l\eta\right\|_{\tilde{C}^\alpha\left(\mathbb{R}^{n+1}_-\setminus E_{\overline{C}'}\right)}\le C.
\end{equation}
Applying the $\tilde{C}^{2+\alpha}$ estimates (see Theorem 4.1 in \cite{ww92}) and the Schauder estimates (see Theorem 1 of Chapter 4 in \cite{f64}), we obtain that
\begin{equation}\label{interior}
\left\|D_x^kD_t^l\eta\right\|_{\tilde{C}^\alpha\left(E_{\overline{C}'}\right)}\le C.
\end{equation}
Combining \eqref{exterior} and \eqref{interior} yields the desired estimate of \eqref{heta}.
\end{proof}

\begin{proof}[Proof of exponential behavior in Theorem \ref{exponentialpma1}]
Applying Lemma \ref{smooth} for sufficiently large $R>0$ and combining Theorem 10 in \cite{f64}, there exists $\Gamma\left(x,t;y,s\right)$, which is the fundamental solution to \eqref{tildeeta}. Notice that the existence of the fundamental solution only requires the uniform parabolicity, boundedness and Hölder continouity of $a_{ij}$. By Lemma \ref{smooth} and the definition of $a_{ij}$
\[
\left|a_{ij}-\delta_{ij}\right|\le C\epsilon,
\]
and we can take $R$ larger to attain $\epsilon>0$ small enough. Then by Theorem 10 in \cite{f64}, the fundamental solution satisfies that for any $\zeta>0$ small
\[
\left|\Gamma\left(x,t;y,s\right)\right|\le C\left(t-s\right)^{-\frac{n}{2}}e^{-\frac{(1-\zeta)|x-y|^2}{4(t-s)}},\quad 0\ge t\ge s> t_*.
\]

Define
\[
v(x,t):=\int_{t_*}^t\int_{\mathbb{R}^n}\Gamma\left(x,t;y,s\right)g(y,s)dy ds
\]
which solves the Cauchy problem
\begin{equation}\label{v}
\left\{\begin{array}{ll}
Lv=g & \text { in } \mathbb{R}^n\times\left(t_*,0\right], \\
v\equiv0 & \text { on } \mathbb{R}^n\times\left\{t=t_*\right\}, 
\end{array}\right.
\end{equation}
For $|x|\ge KR$ with $K$ large enough, there is
\[
\frac{|x-y|}{|x|}\ge \left(\frac{1-3\zeta}{1-2\zeta}\right)^{\frac12}.
\]
Direct computation yields
\begin{equation}\label{vestimate}
\begin{aligned}
\left|v(x,t)\right|&\le C\int_{t_*}^t\int_{B_{R+1}}\left(t-s\right)^{-\frac{n}{2}}e^{-\frac{(1-\zeta)|x-y|^2}{4(t-s)}}dy ds\\
&\le C\zeta^{-\frac{n}{2}}\int_{t_*}^t\int_{B_{R+1}}|x-y|^{-n}e^{-\frac{(1-2\zeta)|x-y|^2}{4(t-s)}}dy ds\\
&\le C\left(\zeta\right)\int_{t_*}^t\int_{B_{R+1}}|x|^{-n}e^{-\frac{(1-3\zeta)|x|^2}{4\left(t-t_*\right)}}dy ds\\
&\le C\left(\zeta\right)e^{-\frac{(1-3\zeta)|x|^2}{4\left(t-t_*\right)}}.
\end{aligned}
\end{equation}
Combining Theorem 16 of Chapter 1 in \cite{f64}, Lemma \ref{aij} and \eqref{modifyidentity}, we obtain 
\[
\eta\equiv v\quad \text{in} \quad\mathbb{R}^n\times\left[t_*,0\right]. 
\]
The estimate of $\eta$ is established from \eqref{vestimate}.

In order to derive estimates for derivatives of $\eta$, we denote for $|x_1|\ge KR$ with $K$ large enough and $t_1\in\left(t_*,0\right]$
\[
\overline{\eta}(x,t):=\eta\left(x_1+\left(\frac{t_1-t_*}{K}\right)^{\frac{1}{2}}x,t_1+\frac{t_1-t_*}{K}t\right),\quad (x,t)\in \mathcal{E}_1.
\]
Then $\overline{\eta}$ satisfies the equation
\begin{equation}\label{etat1}
D_t\overline{\eta}-\overline{a}_{ij}D_{ij}\overline{\eta}=0\quad \text{in}\quad \mathcal{E}_1,
\end{equation}
where 
\[
\overline{a}_{ij}(x,t):=a_{ij}\left(x_1+\left(\frac{t_1-t_*}{K}\right)^{\frac{1}{2}}x,t_1+\frac{t_1-t_*}{K}t\right).
\]
It follows from Lemma \ref{aij} that for every $i,j\in\mathbb{N}$
\[
\left[D_x^iD_t^j\overline{a}_{ij}\right]_{\tilde{C}^\alpha\left(\overline{\mathcal{E}_1}\right)}\le \left(\frac{t_1-t_*}{K}\right)^{\frac{\alpha+i+2j}{2}}\left\|D_x^iD_t^ja_{ij}\right\|_{\tilde{C}^\alpha\left(\mathbb{R}^{n+1}_-\right)}\le C.
\]
Applying the Schauder estimates (see Theorem 1 of Chapter 4 in \cite{f64}), we get that
\[
\left\|\overline{\eta}\right\|_{\tilde{C}^{2+\alpha}\left(\overline{\mathcal{E}_{\frac{1}{2}}}\right)}\le C\left\|\overline{\eta}\right\|_{C^0\left(\overline{\mathcal{E}_1}\right)}.
\]
To estimate $\left\|\overline{\eta}\right\|_{C^0\left(\overline{\mathcal{E}_1}\right)}$, we observe that for $K$ large enough
\[
\frac{\left|x_1+\left(\frac{t_1-t_*}{K}\right)^{\frac{1}{2}}x\right|}{|x_1|}\ge\left(\frac{1-4\zeta}{1-3\zeta}\right)^{\frac12}.
\]
holds for every $x\in B_1$. Thus
\[
\left|\overline{\eta}\left(x,t\right)\right|\le Ce^{-\frac{(1-3\zeta)\left|x_1+\left(\frac{t_1-t_*}{K}\right)^{\frac{1}{2}}x\right|^2}{4\left(t_1+\frac{t_1-t_*}{K}t-t_*\right)}}\le Ce^{-\frac{(1-4\zeta)\left|x_1\right|^2}{4\left(t_1-t_*\right)}}\quad(x,t)\in\mathcal{E}_1
\]
and 
\begin{equation}\label{primaryestimate}
\left\|\overline{\eta}\right\|_{\tilde{C}^{2+\alpha}\left(\overline{\mathcal{E}_{\frac{1}{2}}}\right)}\le Ce^{-\frac{(1-4\zeta)\left|x_1\right|^2}{4\left(t_1-t_*\right)}}.
\end{equation}
It follows from \eqref{etat1} that in $\mathcal{E}_1$
\[
D_t\left(D_x\overline{\eta}\right)-\overline{a}_{ij}D_{ij}\left(D_x\overline{\eta}\right)=D_x\overline{a}_{ij}D_{ij}\overline{\eta},
\]
\[
D_t\left(D_t\overline{\eta}\right)-\overline{a}_{ij}D_{ij}\left(D_t\overline{\eta}\right)=D_t\overline{a}_{ij}D_{ij}\overline{\eta},
\]
\[
D_t\left(D_x^2\overline{\eta}\right)-\overline{a}_{ij}D_{ij}\left(D_x^2\overline{\eta}\right)=D_x\overline{a}_{ij}\otimes D_{ij}\left(D_x\overline{\eta}\right)+D_x^2\overline{a}_{ij}D_{ij}\overline{\eta}.
\]
Combined with the Schauder estimates, we have that
\[
\begin{aligned}
\left\|D_x\overline{\eta}\right\|_{\tilde{C}^{2+\alpha}\left(\overline{\mathcal{E}_{\frac{1}{3}}}\right)}&\le C\left\|D_x\overline{\eta}\right\|_{C^0\left(\overline{\mathcal{E}_{\frac{1}{2}}}\right)}+C\left\|D_x\overline{a}_{ij}\right\|_{\tilde{C}^\alpha\left(\overline{\mathcal{E}_{\frac{1}{2}}}\right)}\left\|D_{ij}\overline{\eta}\right\|_{\tilde{C}^\alpha\left(\overline{\mathcal{E}_{\frac{1}{2}}}\right)}\\
&\le C\left\|\overline{\eta}\right\|_{\tilde{C}^{2+\alpha}\left(\overline{\mathcal{E}_{\frac{1}{2}}}\right)}\le Ce^{-\frac{(1-4\zeta)\left|x_1\right|^2}{4\left(t_1-t_*\right)}},
\end{aligned}
\]
\[
\left\|D_t\overline{\eta}\right\|_{\tilde{C}^{2+\alpha}\left(\overline{\mathcal{E}_{\frac{1}{3}}}\right)}\le C\left\|\overline{\eta}\right\|_{\tilde{C}^{2+\alpha}\left(\overline{\mathcal{E}_{\frac{1}{2}}}\right)}\le Ce^{-\frac{(1-4\zeta)\left|x_1\right|^2}{4\left(t_1-t_*\right)}},
\]
\[
\left\|D_x^2\overline{\eta}\right\|_{\tilde{C}^{2+\alpha}\left(\overline{\mathcal{E}_{\frac{1}{4}}}\right)}\le C\left\|D_x\overline{\eta}\right\|_{\tilde{C}^{2+\alpha}\left(\overline{\mathcal{E}_{\frac{1}{3}}}\right)}\le Ce^{-\frac{(1-4\zeta)\left|x_1\right|^2}{4\left(t_1-t_*\right)}}.
\]
Taking derivatives repeatedly and applying the Schauder estimates, we obtain that for every $i,j\in\mathbb{N}$, there exists $C>0$ depending on $i+2j$, such that
\[
\left\|D_x^iD_t^j\overline{\eta}\right\|_{\tilde{C}^{2+\alpha}\left(\overline{\mathcal{E}_{\frac{1}{5}}}\right)}\le Ce^{-\frac{(1-4\zeta)\left|x_1\right|^2}{4\left(t_1-t_*\right)}}.
\]
Scaling back and taking $(x,t)=(0,0)$, there is
\[
\left|D_x^iD_t^j\eta\left(x_1,t_1\right)\right|\le C\left(t_1-t_*\right)^{-\frac{i+2j}{2}}e^{-\frac{(1-4\zeta)\left|x_1\right|^2}{4\left(t_1-t_*\right)}}.
\]

Now we proof \eqref{better}. We arrange \eqref{tildeeta} to derive that
\[
\left(D_t-\Delta_x\right)\eta=g+\left(a_{ij}-\delta_{ij}\right)D_{ij}\eta,\quad (x,t)\in\mathbb{R}^n\times[t_*,0].
\]
It follows from Theorem \ref{exponentialpma1} that for a positive constant $C_0\ge R+1$ and $\zeta$ small
\[
\left|\left(a_{ij}-\delta_{ij}\right)D_{ij}\eta\right|\le C\left(t-t_*\right)^{-2}e^{-\frac{(1-\zeta)|x|^2}{2(t-t_*)}}\le Ce^{-\frac{|x|^2}{4(t-t_*)}},\quad  |x|\ge C_0,t\in(t_*,0].
\]
Then there exists a smooth function $g_0$ supported in $B_{C_0+1}\times(t_*,0]$ such that
\[
\left|g+\left(a_{ij}-\delta_{ij}\right)D_{ij}\eta\right| \le g_0+Ce^{-\frac{|x|^2}{4(t-t_*)}},\quad (x,t)\in\mathbb{R}^n\times(t_*,0].
\]
Therefore from Theorem 16 of Chapter 1 in \cite{f64}, Lemma \ref{aij} and \eqref{modifyidentity}, we have that for $t\in(t_*,0]$
\[
\begin{aligned}
|\eta|&=\left|\int_{t_*}^t\int_{\mathbb{R}^n}(t-s)^{-\frac{n}{2}}e^{-\frac{|x-y|^2}{4(t-s)}}\left[g+\left(a_{ij}-\delta_{ij}\right)D_{ij}\eta\right](y,s)dyds\right|\\
&\le C\int_{t_*}^t\int_{\mathbb{R}^n}(t-s)^{-\frac{n}{2}}e^{-\frac{|x-y|^2}{4(t-s)}}e^{-\frac{|y|^2}{4(s-t_*)}}dyds\\
&\quad+\int_{t_*}^t\int_{B_{C_0+1}}(t-s)^{-\frac{n}{2}}e^{-\frac{|x-y|^2}{4(t-s)}}g_0(y,s)dyds
\end{aligned}
\]
We have from Lemma 3 of Chapter 1 in \cite{f64} that
\begin{equation}\label{part1}
\int_{t_*}^t\int_{\mathbb{R}^n}(t-s)^{-\frac{n}{2}}e^{-\frac{|x-y|^2}{4(t-s)}}e^{-\frac{|y|^2}{4(s-t_*)}}dyds\le C(t-t_*)e^{-\frac{|x|^2}{4(t-t_*)}}.
\end{equation}
While
\begin{equation}\label{part2}
\begin{aligned}
\int_{t_*}^t\int_{B_{C_0+1}}(t-s)^{-\frac{n}{2}}e^{-\frac{|x-y|^2}{4(t-s)}}g_0(y,s)dyds&\le C\int_{t_*}^t(t-s)^{-\frac{n}{2}}e^{-\frac{|x|^2-2(C_0+1)|x|}{4(t-s)}}ds\\
&=C\int_0^{t-t_*}s^{-\frac{n}{2}}e^{-\frac{|x|^2-2(C_0+1)|x|}{4s}}ds.
\end{aligned}
\end{equation}
For $|x|$ large enough, there is
\[
|x|^2-2(C_0+1)|x|>0.
\]

We claim that for $\delta>0$ bounded and $A>0$ large enough, 
\begin{equation}\label{calculas}
\int_0^\delta s^{-\frac{n}{2}}e^{-\frac{A}{s}}ds\le 2\delta^{2-\frac{n}{2}}A^{-1}e^{-\frac{A}{\delta}}.
\end{equation}
Actually for $n>4$
\[
\begin{aligned}
\int_0^\delta s^{-\frac{n}{2}}e^{-\frac{A}{s}}ds&=\int_0^\delta s^{2-\frac{n}{2}}A^{-1}\left(e^{-\frac{A}{s}}\right)'ds\\
&=s^{2-\frac{n}{2}}A^{-1}e^{-\frac{A}{s}}\Big|_0^{\delta}-\left(2-\frac{n}{2}\right)A^{-1}\int_0^\delta s^{1-\frac{n}{2}}e^{-\frac{A}{s}}ds\\
&\le\delta^{2-\frac{n}{2}}A^{-1}e^{-\frac{A}{\delta}}-\left(2-\frac{n}{2}\right)A^{-1}\delta\int_0^\delta s^{-\frac{n}{2}}e^{-\frac{A}{s}}ds\\
&\le\delta^{2-\frac{n}{2}}A^{-1}e^{-\frac{A}{\delta}}+ CA^{-1}\int_0^\delta s^{-\frac{n}{2}}e^{-\frac{A}{s}}ds.
\end{aligned}
\]
Then for $A$ large enough \eqref{calculas} holds. For $n=1,2,3$, there is directly
\[
\int_0^\delta s^{-\frac{n}{2}}e^{-\frac{A}{s}}ds\le \delta^{2-\frac{n}{2}}A^{-1}e^{-\frac{A}{\delta}}
\]
from the second equality in the above estimate. The case for $n=4$ is easier.

Therefore by \eqref{calculas} and the second inequality of \eqref{part2} we get that for $|x|$ large enough
\[
\begin{aligned}
&\int_{t_*}^t\int_{B_{C_0+1}}(t-s)^{-\frac{n}{2}}e^{-\frac{|x-y|^2}{4(t-s)}}g_0(y,s)dyds\\
&\le C(t-t_*)^{2-\frac{n}{2}}\left(|x|^2-2(C_0+1)|x|\right)^{-1}e^{-\frac{|x|^2-2(C_0+1)|x|}{4(t-t_*)}}\\
&\le C(t-t_*)^{2-\frac{n}{2}}|x|^{-2}e^{-\frac{|x|^2-2(C_0+1)|x|}{4(t-t_*)}}.
\end{aligned}
\]
Combined with \eqref{part1} we arrive at
\[
\begin{aligned}
|\eta|&\le C(t-t_*)e^{-\frac{|x|^2}{4(t-t_*)}}+C(t-t_*)^{2-\frac{n}{2}}|x|^{-2}e^{-\frac{|x|^2-2(C_0+1)|x|}{4(t-t_*)}}\\
&\le C(t-t_*)^{2-\frac{n}{2}}|x|^{-2}e^{-\frac{|x|^2-2(C_0+1)|x|}{4(t-t_*)}}, \quad |x|\ge C.
\end{aligned}
\]
Untill now we attained \eqref{better}.
\end{proof}

\begin{proof}[proof of Remark \ref{matrixlimit}]
In order to derive \eqref{optimal}, we combine the concavity of the log function in $\mathbb{R}^+$ and the function $\log\det M$ for $n$ order symmetric positive definite matrix $M$ to get that
\[
\log f=\log\det D_x^2u-\log\det I+\log\left(-u_t\right)-\log1\le \Delta_x\eta-\eta_t.
\]
Let 
\[
u_0(x,t):=-\int_{-1}^t\int_{\mathbb{R}^n}\left(4\pi(t-s)\right)^{-\frac{n}{2}}e^{-\frac{|x-y|^2}{4(t-s)}}\log f(y,s)dyds.
\]
Then $u_0$ satisfies the equation
\[
\left(D_t-\Delta_x\right)u_0=-\log f\quad\text{in}\quad\mathbb{R}^n\times\left[-1,0\right].
\]
and the estimate
\begin{equation}\label{cal0}
\begin{aligned}
u_0(x,t)&\le-C^{-1}\int_{-1}^{t}\int_{B_1}(t-s)^{-\frac{n}{2}}e^{-\frac{|x-y|^2}{4(t-s)}}\left(s+1\right)^\alpha dyds\\
&\le -C^{-1}\int_{-1}^{t}(t-s)^{-\frac{n}{2}}e^{-\frac{|x|^2+2|x|}{4(t-s)}}\left(s+1\right)^\alpha ds\\
&= -C^{-1}\int_0^{t+1}r^{-\frac{n}{2}}e^{-\frac{|x|^2+2|x|}{4r}}\left(t+1-r\right)^\alpha  dr\\
&\le -C^{-1}\left(\left(1-\beta\right)\left(t+1\right)\right)^\alpha \int_0^{\beta\left(t+1\right)}r^{-\frac{n}{2}}e^{-\frac{|x|^2+2|x|}{4r}} dr,
\end{aligned}
\end{equation}
where $\beta\in(0,1)$ $x\in\mathbb{R}^n$ and $t\in(-1,0)$. 

We claim that for bounded $\delta>0$ and large $A>0$
\begin{equation}
\int_0^{\delta}s^{-\frac{n}{2}}e^{-\frac{A}{s}}ds\ge \frac12\delta^{2-\frac{n}{2}}A^{-1}e^{-\frac{A}{\delta}}.
\end{equation}
In fact, integrating by parts gives that
\begin{equation}\label{cal1}
\begin{aligned}
\int_0^{\delta}s^{-\frac{n}{2}}e^{-\frac{A}{s}}ds=\delta^{2-\frac{n}{2}}A^{-1}e^{-\frac{A}{\delta}}-\left(2-\frac{n}{2}\right)A^{-1}\int_0^\delta s^{1-\frac{n}{2}}e^{-\frac{A}{s}}ds.
\end{aligned}
\end{equation}
For $n\ge4$, there is
\[
\begin{aligned}
\int_0^{\delta}s^{-\frac{n}{2}}e^{-\frac{A}{s}}ds\ge\delta^{2-\frac{n}{2}}A^{-1}e^{-\frac{A}{\delta}}.
\end{aligned}
\]
For $1\le n\le3$, we get from \eqref{cal1} that for $A$ large enough
\[
\begin{aligned}
\int_0^{\delta}s^{-\frac{n}{2}}e^{-\frac{A}{s}}ds&=\delta^{2-\frac{n}{2}}A^{-1}e^{-\frac{A}{\delta}}\left[1-\left(2-\frac{n}{2}\right)A^{-1}\delta\right]\\
&\quad+A^{-2}\left(2-\frac{n}{2}\right)\left(3-\frac{n}{2}\right)\int_0^{\delta}s^{2-\frac{n}{2}}e^{-\frac{A}{s}}ds\\
&\ge \frac12\delta^{2-\frac{n}{2}}A^{-1}e^{-\frac{A}{\delta}}.
\end{aligned}
\]
This completes the proof of the claim.

It follows from \eqref{cal0} that 
\[
u_0(x,t)\le -C^{-1}\left(t+1\right)^{2+\alpha-\frac{n}{2}}e^{-\frac{|x|^2+2|x|}{4(t+1)}}.
\]
By the comparison principle and the fact that $\eta,u_0\rightarrow0$ as $|x|\rightarrow\infty$
\[
\eta\le u_0\quad\text{in}\quad\mathbb{R}^n\times\left[-1,0\right].
\]
Thus for $\left|x\right|$ large enough the estimate in the remark holds for $\eta$.
\end{proof}

\noindent {\bf Funding:} J. Bao is supported by the National Natural Science Foundation of China (No. 12371200) and the Beijing Natural Science Foundation (No. 12526518). Z. Liu is supported by the National Natural Science Foundation of China (No. 12501253).

\section*{Declarations}
\subsection*{Competing Interests}
The authors declare no competing interests.

\medskip

\bibliographystyle{plain}
\def\cprime{$'$}

\end{document}